# Beyond Fixed Parking Depots in On-Demand Transportation: The Base Loop for Coordinated Fleet Deployment

Hiroyuki Hasada [a*], Motoya Ueda [b], Yudai Honma [a]

[a] Institute of Industrial Science, The University of Tokyo, Komaba 4-6-1, Meguro-ku, Tokyo 153-8505, Japan
[b] Graduate School of Engineering, The University of Tokyo, Hongo 7-3-1, Bunkyo-ku, Tokyo 113-0033, Japan

[*] Corresponding Author: Hiroyuki Hasada
Institute of Industrial Science, The University of Tokyo
Komaba 4-6-1, Meguro-ku, Tokyo 153-8505, Japan
Phone: +81-3-5452-6379
Email: hasada@iis.u-tokyo.ac.jp
ORCID iD: 0000-0001-7200-7322

## Abstract

The emergence of on-demand transportation using autonomous vehicles, such as robotaxis and food delivery vehicles, offers opportunities to reshape how vehicles are staged between service requests. However, existing fleet deployment strategies largely rely on fixed parking depots, limiting spatial flexibility and responsiveness to fluctuating demand in urban environments. This study proposes the “Base Loop,” a continuous operational base for coordinated fleet deployment, in which idle vehicles circulate or wait along a closed-loop road corridor. The loop enables spatially balanced fleet distribution by coordinating idle-vehicle positions through one-dimensional rebalancing and allows vehicles to rejoin it at nearby points after the final drop-off. We compare loop-based deployment with coordinated and uncoordinated point-based deployments using analytical queuing models and simulations based on geometric travel distance distributions and stochastic arrivals. We also implement a discrete-event dispatch simulation on a stylized road network representing Woven City, a futuristic smart city in Japan. The Base Loop reduces blocking probability and shortens service times relative to point-based deployments, especially under high demand. Coordinated deployment also improves robustness under spatially concentrated demand. The analysis shows that the Base Loop requires fewer vehicles to meet a service-level target and that simplified queuing models can provide useful approximations of fleet performance, offering practical implementation advantages. The energy analysis suggests that in-motion charging along the corridor can meet operational energy requirements. The proposed concept highlights how urban streets can function as operational infrastructure, with implications for road and parking space allocation and energy integration with fleet operations.

## 1. Introduction

### *1.1. Background and Motivation*

Connected and autonomous vehicles (CAVs) are steadily moving from research and development contexts into real-world deployment, with various mobility and logistics applications beginning to emerge. For instance, autonomous robotaxis, such as Waymo and Apollo Go, are already undergoing pilot operations and offering commercial services in urban areas across the United States and China, which lead global CAV deployment (ITF, 2023). Similar applications for ride-sharing (Islam et al., 2023) and emergency medical transport (Winter et al., 2018) are also being considered. Furthermore, CAVs are increasingly expanding beyond human mobility to include goods delivery; in particular, last-mile food delivery services have started incorporating delivery robots or drones, such as those developed by Starship Technologies and Uber Eats (Alverhed et al., 2024) (**Figure 1**). This growing interest and early adoption in mobility and logistics applications have fueled expectations that CAV-based services could help address driver shortages (Schuster et al., 2023).

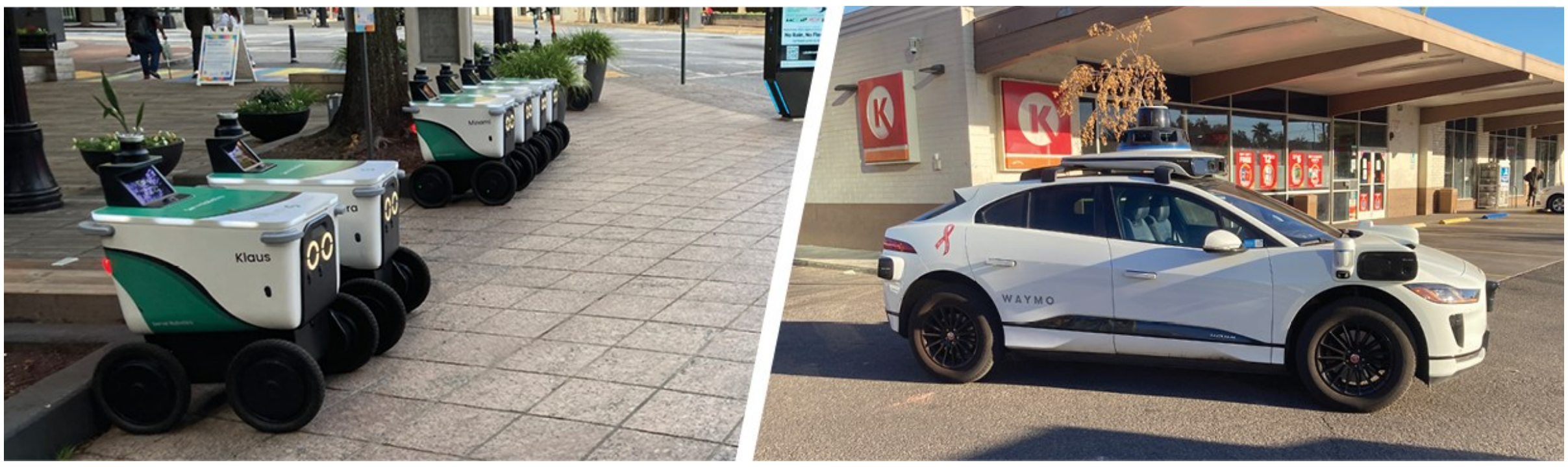

**Figure 1.** Examples of commercial deployments of food delivery robots (left) and autonomous robotaxis (right) in the United States.

The rising deployment of CAVs is closely tied to the growing trend toward on-demand transportation services for both people and goods (Greenblatt and Shaheen, 2015; Srinivas et al., 2022). Such services operate on a request-driven basis, typically following a route from a designated base to a pickup location, then to a drop-off location, and finally returning to the base (Cordeau et al., 2007). This structure enhances efficiency and flexibility, compared to fixed-route systems, by reducing deadheading and adapting dynamically to users’ needs. Thus, these services, including demand-responsive transit, are becoming increasingly vital in both urban and rural areas as a response to social challenges such as workforce shortages and vehicle supply constraints (Brake et al., 2004; Melo et al., 2024). The integration of CAVs into these services is expected to improve performance further by reducing operational costs and enabling responsive fleet control that can accommodate localized demand fluctuations (Alotaibi et al., 2023; Ke et al., 2024; Patricio et al., 2025).

A distinctive feature of CAVs is their ability for vehicle-to-vehicle and vehicle-to-infrastructure (V2I) communication, allowing them to coordinate dynamically with other vehicles and the traffic environment, thereby enabling highly efficient dispatch and rebalancing strategies (Tavor and Raviv, 2023). For instance, in robotaxis, vehicles’ positions can be dynamically rebalanced and held in anticipation of future ride requests, based on demand forecasts. Such coordinated control has the potential to reduce the number of vehicles required while maintaining high levels of responsiveness, thereby improving spatial efficiency in operations (Hörl et al., 2019; Ruch et al., 2021). However, achieving continuous large-scale coordination solely through decentralized communication in completely unconstrained space is neither technically nor practically straightforward. Even with vehicle-to-everything (V2X) technologies, system-wide coordination faces technical challenges such as sensor inaccuracy, communication delays, and real-time computational burdens (Eskandarian et al., 2021; Zhang et al., 2025), as well as practical issues like infrastructure heterogeneity and the absence of standardized and consistently represented operational design domains (Mehlhorn et al., 2023). In other words, connectivity alone does not guarantee scalable coordination. Effective coordination requires not only inter-vehicle communication and path planning, but also spatially structured infrastructure that can define controllable operational corridors. The explicit definition of such controllable space conditions can significantly enhance the effectiveness, stability, and scalability of coordinated vehicle operations.

Notably, the ability of CAVs to respond to service requests without human drivers can fundamentally alter the assumptions behind vehicle staging and depot placement (Winter et al., 2021; Milakis et al., 2017). Unlike traditional services that rely on static parking infrastructure, driverless vehicles are no longer constrained by drivers' waiting needs and can be positioned more flexibly (Othman, 2022; Zhang and Guhathakurta, 2017). This flexibility creates opportunities to reduce reliance on fixed parking depots, whose locations and capacities may constrain fleet operations in urban areas. Realizing these opportunities calls for new approaches to organizing vehicle staging within urban road networks.

## *1.2. Contributions*

Our study proposes a novel spatially structured operational base for on-demand transportation services in the CAV era, termed the “Base Loop.” Unlike fixed parking depots, the Base Loop is a designated closed-loop road corridor serving as a continuous operational base where idle vehicles can circulate or wait, with their positions dynamically coordinated in response to service demand. This approach offers an alternative to depot-based vehicle staging by integrating fleet operations with the spatial structure of urban road networks. It also offers a spatially managed alternative to unconstrained cruising by empty CAVs, which may generate additional traffic (Millard-Ball, 2019). **Figure 2** presents a visual illustration of the Base Loop as applied to delivery robots.

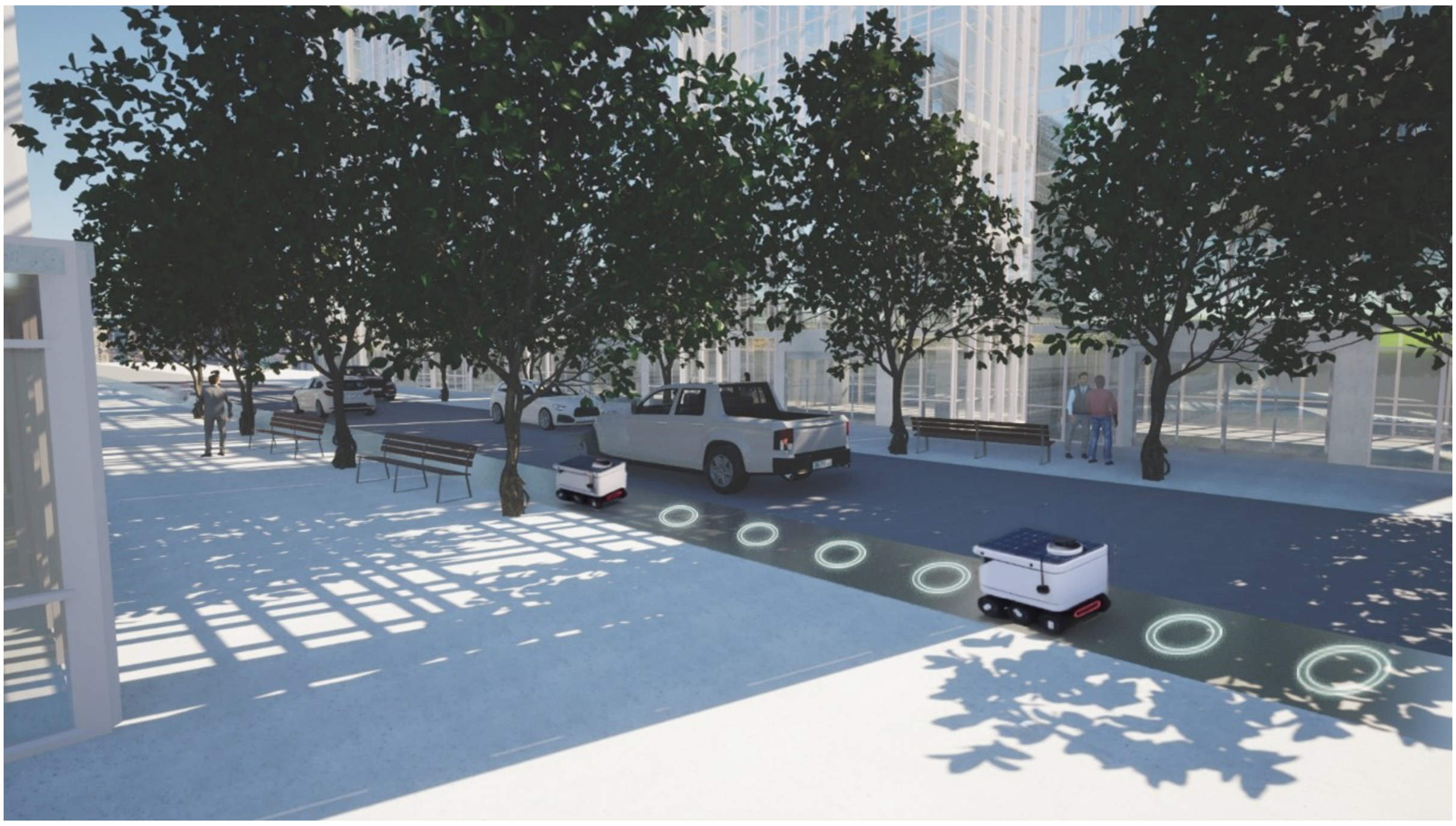

**Figure 2.** A visual illustration of the Base Loop for delivery robots.

Previous classifications of CAV operations have considered mathematical fleet management problems (Hyland and Mahmassani, 2017), shared services (Narayanan et al., 2020), vehicle coordination mechanisms (Mariani et al., 2022), and information and communication technologies (Shibayama and Emberger, 2020). Our comparison instead links two dimensions of fleet deployment: the spatial configuration of vehicle bases and the degree of fleet coordination. **Figure 3** illustrates three strategies considered in this study: base points with no coordination (BPN), where vehicles operate independently from fixed bases; base points with coordination (BPC), where idle vehicles are rebalanced among fixed bases; and Base Loop with coordination (BLC), where vehicles circulate or wait along a designated closed-loop corridor under coordinated repositioning. Unlike point-based strategies, BLC enables flexible vehicle positioning along a continuous corridor while maintaining spatially balanced service coverage through dynamic coordination. Here, coordination encompasses both centralized control and decentralized cooperative interactions and refers to fleet-wide management of idle-vehicle positions rather than request matching alone.

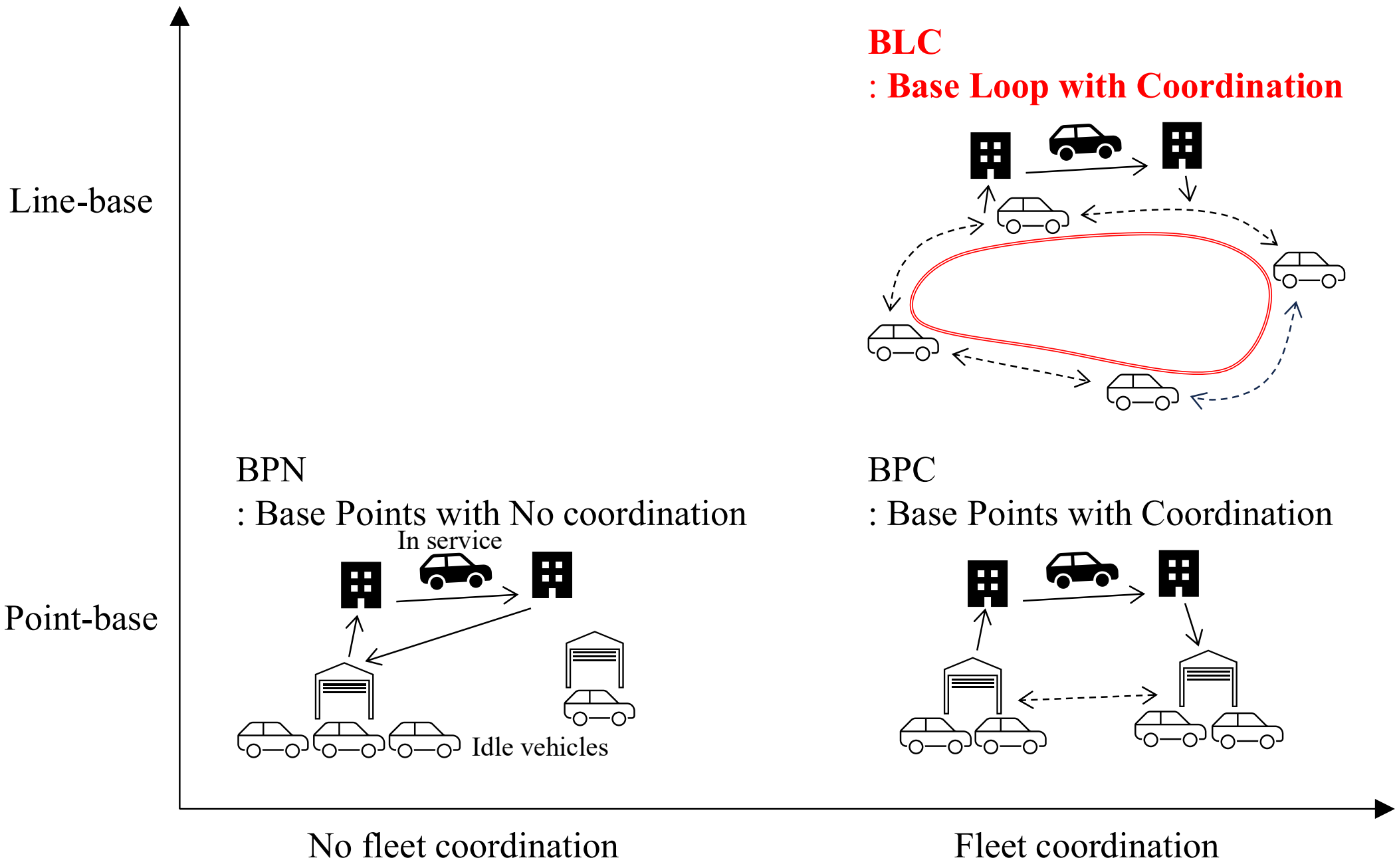

**Figure 3.** Comparison of three fleet deployment strategies in on-demand transportation services.

We address a research gap in evaluating line-based fleet deployment by combining queuing models with geometric distance distributions. Classical hypercube queuing models (Larson, 1974) capture spatial variation in service response but do not directly represent line-based deployments with dynamically changing coverage. Our framework accounts for dynamically assigned responsibility zones and travel distances, enabling comparisons with coordinated and uncoordinated point-based strategies. Although exact analysis of BLC is difficult, equivalent coordinated point-based models provide practical approximations. We complement this analysis with a dispatch simulation in Woven City, a smart city under development in Japan that serves as a living laboratory for future mobility, modeling vehicle assignment, routing, and repositioning. These analyses demonstrate how fleet deployment strategies affect service reliability and fleet requirements, with BLC offering advantages under high demand. The four main advantages of the Base Loop are summarized as follows:

- *Efficient rebalancing of idle vehicles.* Idle vehicles may circulate or remain stationary along the loop, adjusting their positions as vehicles are dispatched to maintain balanced service coverage. The continuous, one-dimensional structure of the loop can simplify spatial coordination compared with rebalancing across multiple fixed depots or dispersed locations.
- *Efficient return after service completion.* Following passenger drop-off or goods

delivery, vehicles can rejoin the loop at a nearby point rather than return to a fixed depot. This flexibility may shorten return travel distances and times and contribute to more efficient vehicle operations. Together with efficient rebalancing, shorter return trips can reduce the fleet size required to meet a given service-level target.

- *Reduced reliance on fixed parking infrastructure.* By allowing vehicles to wait and reposition along the loop, the Base Loop moves the waiting space of idle vehicles from parking facilities to the street network itself, offering a broader vision for decentralized and adaptive urban mobility. However, facilities for vehicle storage and maintenance may still be necessary, and vehicles waiting or circulating along the loop would occupy road space.
- *Integration of energy supply with fleet operations*. For autonomous delivery robots, limited operating range can necessitate local charging depots near delivery areas, where securing space can be challenging (Alverhed et al., 2024). Emerging in-motion power supply technologies, such as Dynamic Wireless Power Transfer (DWPT) (Miller et al., 2015) and overhead-line systems (Plötz et al., 2019), offer opportunities to integrate energy supply into road corridors. When equipped with such technologies, the Base Loop could enable compatible vehicles to recharge while circulating, potentially reducing reliance on separate charging facilities and supporting continuous fleet operations.

Overall, BLC combines the stability of fixed bases with the flexibility of continuous vehicle repositioning. The loop serves as a continuous operational base, providing responsive yet structured service coverage through real-time vehicle repositioning in response to local service requests. Particularly in dense cities where space is scarce, this approach could potentially free urban space for other public uses, such as walking, cycling, and greenery. We further outline an implementation pathway, from bounded smart-city districts to dedicated urban corridors, clarifying the roles of road authorities, communication providers, and mobility service operators. This perspective treats streets not only as space for movement but as shared infrastructure on which fleet operations, urban space, and energy supply are planned together.

## 2. Queuing Models of Fleet Deployment Strategies

To evaluate the operational efficiency of different deployment strategies for on-demand passenger and delivery services, we developed a stylized queuing model with a circular service area. As illustrated in **Figure 4**, three types of fleet deployment strategies, BPN, BPC and BLC, differ in their geometric configuration (points or a loop) and the degree of fleet coordination. In all three strategies, idle vehicles respond to incoming requests, but their spatial distribution and repositioning rules differ, determining how service coverage is maintained. These three strategies allow us to separately assess the two key benefits of BLC: fleet coordination and loop-based vehicle deployment. Specifically, comparing BPN with BPC evaluates the benefit of coordination under the same point-based configuration, whereas comparing BPC with BLC evaluates the additional benefit of replacing fixed point bases with a loop corridor under coordinated operations.

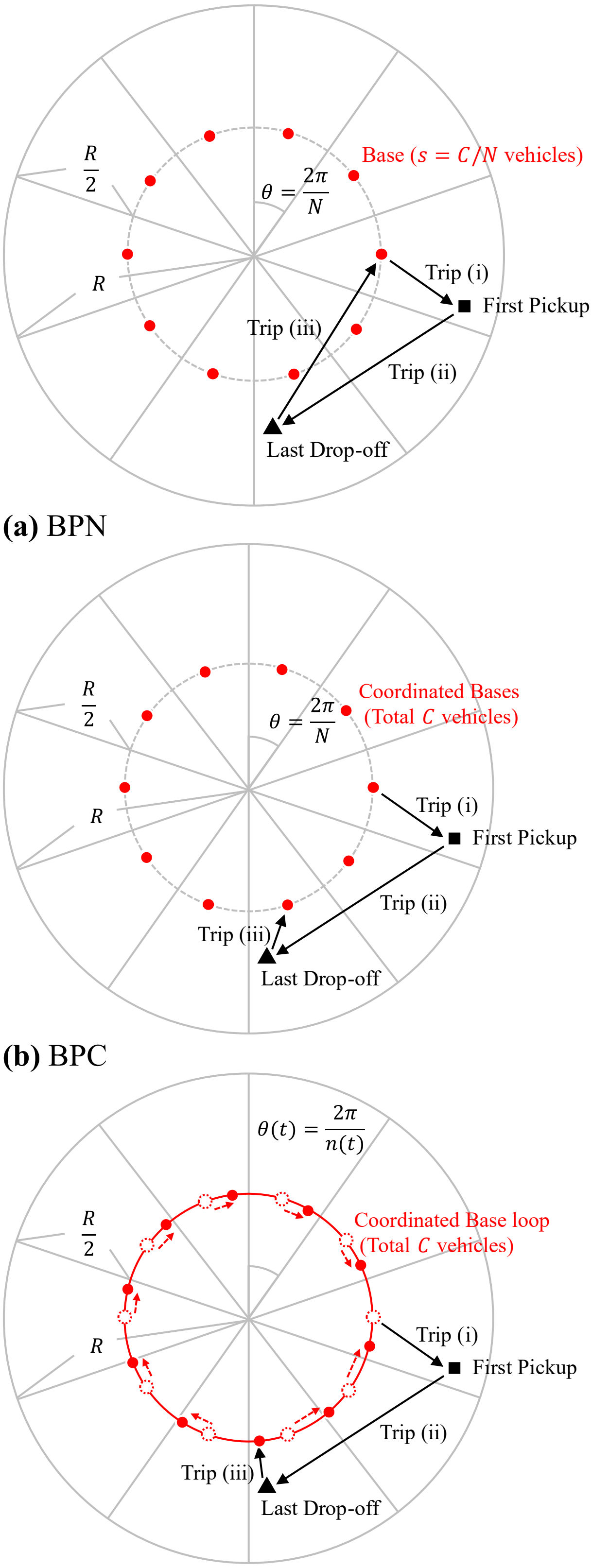

**(a)** BPN

**(b)** BPC

**(c)** BLC

**Figure 4.** Fleet operations across fleet deployment strategies.

The three strategies can be formulated as queuing models, as summarized in **Table 1**. Let $C$ denote the total number of vehicles and $N$ the number of base points. We assume that requests arrive according to a Poisson process with a total arrival rate $\lambda$ across the entire circular service area, and that their spatial pickup origins and drop-off destinations are uniformly distributed throughout the area. Service times are not assumed to follow an exponential distribution; rather, they are defined as random variables analytically derived from geometric distance distributions. In BPN, vehicles are partitioned into $N$ independent groups of size $s := C/N$, yielding a service time distribution $G_{\text{bpn}}$ that includes return travel to the original base. In BPC, vehicles are pooled across bases while retaining the same angular partition, and the return trip is made to the nearest base, resulting in a shorter expected return distance and a service time distribution $G_{\text{bpc}}$ that differs from BPN. In BLC, the angular responsibility per idle vehicle varies over time as $2\pi/n(t)$, where $n(t)$ is the number of idle vehicles on the loop. Consequently, the service time distribution $G_{\text{blc}}$ depends on the instantaneous system state through time-varying departure distances. The following subsections describe the details for each strategy.

**Table 1.** Queuing model components across fleet deployment strategies

| **Strategy** | **BPN**<br>: Base Points with No Coordination | **BPC**<br>: Base Points with Coordination | **BLC**<br>: Base Loop with Coordination |
| --- | --- | --- | --- |
| **Queuing model** | $M/G_{\text{bpn}}/s/(s-1)$<br>(N systems) | $M/G_{\text{bpc}}/C/(C-N)$ | $M/G_{\text{blc}}/C/(C-N)$ |
| **Arrival process** | Poisson | Poisson | Poisson |
| **Service time (trip distance)** | $G_{\text{bpn}}$ | $G_{\text{bpc}}$ | $G_{\text{blc}}$ |
| Angular coverage | $2\pi/N$ | $2\pi/N$ | $2\pi/n(t)$ |
| Trip (i)<br>(base → pickup) | From a nearby base | From a nearby base | From a nearby point on the loop |
| Trip (ii)<br>(pickup → drop-off) | From the first pickup to the destination(s) | From the first pickup to the destination(s) | From the first pickup to the destination(s) |
| Trip (iii)<br>(return) | To the original base | To the nearest base | To the nearest point on the loop |
| **Server count (vehicle count per queuing system)** | $s := C/N$ | $C$ | $C$ |
| **In-service vehicle capacity** | $s - 1 := C/N - 1$ | $C - N$ | $C - N$ |

### *2.1 BPN: Base Points with No Coordination*

In the BPN strategy, $C$ vehicles are pre-assigned to $N$ fixed bases, so that each base has exactly $s := C/N$ vehicles. When a customer request is received, the system selects the closest base point to the request origin and dispatches one idle vehicle from that base, if available.

Because vehicles are statically allocated to bases, some bases may reach their service capacity even when vehicles are available at other bases. Importantly, vehicles at other bases are not repositioned, even if demand is temporarily concentrated elsewhere. This can lead to an increased rejection of requests, especially under clustered demand. We modeled each base as an M/G/s/(s−1) queuing model, where at most s−1 vehicles can be in service simultaneously, ensuring that at least one vehicle remains available at each base. This constraint reserves a total of N available vehicles across the fleet, consistent with the BPC and BLC strategies. Requests are rejected when this service capacity is reached. While vehicles are in service, they are unavailable to serve other requests.

To define the service rate, we considered the geometric and spatial properties of this configuration. The circular city has a radius $R$ and is assumed to be equipped with an infinitely dense radial and ring-shaped road network. Each base is responsible for a fan-shaped sector covering an angle of $\theta := 2\pi/N$ and located at a location halfway between the center and the city's boundary. Each dispatched vehicle moves in the following sequence: (i) a departure trip from the base to the first pickup location (e.g., passenger origin or delivery store), (ii) trips from the first pickup location via pickups/drop-offs to the last drop-off, and (iii) a return trip from the last drop-off location to the same fixed base where it started, as shown in **Figure 4(a)**. The travel distances, which are based on the Moscow or Karlsruhe metrics (Klein, 1988; Klein, 1989), of the three segments are evaluated to derive the distribution of the total service time $G_{\text{bpn}}$.

In trip segment (i), the vehicle departs halfway between the center and the boundary of the circle and travels to the first pickup point, which is uniformly distributed within the sector. Following the methodology by Ukai and Kurita (2002), the random variable of radiation-ringed travel distance, denoted as $D_{\text{bpn1}}$, and its expected value, denoted as $d_{\text{bpn1}}(\theta)$, are calculated as follows:

$$
\begin{aligned}
&D_{\text{bpn1}} \sim f_{\text{bpn1}}(x|\theta) \\
&= \begin{cases}
\dfrac{4x^2 + 8Rx}{\theta R^3}, & 0 \leq x \leq \dfrac{\theta R}{4}, \\
\dfrac{8\theta x - (\theta^2 - 6\theta + 16)R}{4R^2(\theta - 2)}, & \dfrac{\theta R}{4} \leq x \leq \dfrac{R}{2}, \\
\dfrac{-16x^2 + 8(\theta - 2)Rx - (\theta^2 - 4\theta - 12)R^2}{4\theta R^3}, & \dfrac{R}{2} \leq x \leq \dfrac{\theta R}{4} + \dfrac{R}{2},
\end{cases}
\end{aligned} \tag{1}
$$

$$
d_{\text{bpn1}}(\theta) = \frac{(11\theta + 24)R}{96}, \tag{2}
$$

where $f_{\text{bpn1}}(x|\theta)$ denotes the probability density function of the radiation-ringed travel distance $x$.

In trip segment (ii), the vehicle departs from the first pickup location and visits an additional destination or destinations, which are uniformly distributed in the circular city. For simplicity, we modeled the random variable of the travel distance, denoted as $D_{\text{bpn2}}$, to follow an exponential distribution and derive its expectation value, denoted as $d_{\text{bpn2}}$.

$$
D_{\text{bpn2}} \sim f_{\text{bpn2}}(x) = \mu_2 e^{-\mu_2 x}, \tag{3}
$$

$$
d_{\text{bpn2}} = \frac{1}{\mu_2}, \tag{4}
$$

where $f_{\text{bpn2}}(x)$ denotes the probability density function of $x$, and $\mu_2$ is the reciprocal of the mean of the distribution.

In trip segment (iii), the vehicle returns from its last drop-off location to the original base, which is located halfway between the center and the boundary of the circle. The random variable of its travel distance, denoted as $D_{\text{bpn3}}$, and its expectation value, denoted as $d_{\text{bpn3}}$, are derived from the formulations proposed by Kurita and Tanaka (2008).

$$D_{\text{bpn3}} \sim f_{\text{bpn3}}(x) = \begin{cases} \dfrac{2x^2 + 4Rx}{\pi R^3}, & 0 \le x \le \dfrac{R}{2}, \\ \dfrac{4(\pi - 3)x + (11 - 2\pi)R}{2\pi R^2}, & \dfrac{R}{2} \le x \le R, \\ \dfrac{-4x^2 + 4(\pi - 1)Rx + (7 - 2\pi)R^2}{2\pi R^3}, & R \le x \le \dfrac{3R}{2}, \end{cases} \tag{5}$$

$$d_{\text{bpn3}} = \frac{7R}{6} - \frac{11R}{12\pi}, \tag{6}$$

where $f_{\text{bpn3}}(x)$ denotes the probability density function of $x$.

The random variable of the total service time $G_{\text{bpn}}$ is computed by summing the three travel distances and dividing by the vehicle speed $v$.

$$G_{\text{bpn}} = \frac{D_{\text{bpn1}} + D_{\text{bpn2}} + D_{\text{bpn3}}}{v}. \tag{7}$$

The average service rate $\mu_{\text{bpn}}$ is defined as the reciprocal of the expected service time.

$$\mu_{\text{bpn}} = \frac{v}{d_{\text{bpn1}} + d_{\text{bpn2}} + d_{\text{bpn3}}}. \tag{8}$$

This lack of coordination can lead to inefficiencies, as vehicle shortages can occur locally, even if the total supply is sufficient. Note that the service time in this model includes only travel time. Time spent on pick up, drop off, or unloading has been omitted for simplicity.

### *2.2 BPC: Base Points with Coordination*

In this strategy, $N$ vehicle bases are evenly distributed across the circular service area, as in the BPN strategy; however, vehicles are not rigidly assigned to specific bases. Instead, idle vehicles are dynamically reallocated across bases to ensure that no single base becomes depleted, as shown in **Figure 4(b)**. This coordinated rebalancing allows for a more efficient use of the vehicle fleet by responding flexibly to the spatial and temporal variations in demand. As a result, the system can be viewed as a unified service area governed by a single M/G/C/(C-N) loss system, where $C$ represents the total number of vehicles available for dispatch. In this model, the system is assumed to reach its service capacity when the number of vehicles in service reaches $C - N$, ensuring that at least $N$ vehicles remain available for repositioning to base points.

As in BPN, each dispatched vehicle performs the same consecutive trips, except for the return trip, segment (iii). In this coordinated system, the return destination in trip segment (iii) is not necessarily to the original base, but rather to the closest available base point. Let $D_{\text{bpc1}}, D_{\text{bpc2}}, D_{\text{bpc3}}$ represent the travel distances of the three trips. The random variables $D_{\text{bpc1}}$ and $D_{\text{bpc3}}$ follow the same distribution as $D_{\text{bpn1}}$ in BPN, while $D_{\text{bpc2}}$ is modeled identically to $D_{\text{bpn2}}$.

$$D_{\text{bpc1}} \sim f_{\text{bpn1}}(x|\theta), \tag{9}$$

$$D_{\text{bpc2}} \sim f_{\text{bpn2}}(x), \tag{10}$$

$$D_{\text{bpc3}} \sim f_{\text{bpn1}}(x|\theta), \tag{11}$$

$$d_{\text{bpc1}} = d_{\text{bpn1}}(\theta), \tag{12}$$

$$d_{\mathrm{bpc2}} = d_{\mathrm{bpn2}}, \tag{13}$$

$$d_{\mathrm{bpc3}} = d_{\mathrm{bpn1}}(\theta), \tag{14}$$

where $d_{bpc1}$, $d_{bpc2}$, and $d_{bpc3}$ represent the expected values of their respective travel distance distributions. Therefore, the total service time $G_{\mathrm{bpc}}$ and the average service rate $\mu_{\mathrm{bpc}}$ are expressed as follows:

$$G_{\mathrm{bpc}} = \frac{D_{\mathrm{bpc1}} + D_{\mathrm{bpc2}} + D_{\mathrm{bpc3}}}{v}, \tag{15}$$

$$\mu_{\mathrm{bpc}} = \frac{v}{2d_{\mathrm{bpn1}} + d_{\mathrm{bpn2}}}. \tag{16}$$

This result highlights that the expected return distance is shorter than in the non-coordination strategy, due to flexible rebalancing, thereby shortening the total service time. Consequently, the service rate $\mu_{\mathrm{bpc}}$ exceeds $\mu_{\mathrm{bpn}}$, implying that each vehicle can serve more requests per unit time. Compared with BPN, BPC thus demonstrates the benefit of fleet coordination within a point-based configuration, reducing local vehicle shortages and improving service reliability.

### *2.3 BLC: Base Loop with Coordination*

In this strategy, vehicles are not stationed at fixed base points, but are instead continuously distributed along a circular route, referred to as the Base Loop, located at a radius of $R/2$ from the center of the service area. This coordination strategy allows the fleet to maintain proximity to all parts of the city by enabling idle vehicles to circulate continuously along the loop, as shown in **Figure 4(c)**. As demand arises, the system dynamically assigns responsibility zones to each idle vehicle, so that vehicles are evenly spaced along the loop and each covers an angular segment $\theta(t) := 2\pi/n(t)$, where $n(t)$ denotes the number of idle vehicles at time $t$. This coordination helps vehicles respond flexibly to real-time spatial and temporal variations in demand. For analytical tractability, we assume that idle vehicles are evenly distributed along the loop, without explicitly modeling the time required for repositioning.

Each dispatched vehicle performs the same sequence of three-segment trips, as in the previous strategies. Let the random variables $D_{\mathrm{blc1}}$, $D_{\mathrm{blc2}}$, and $D_{\mathrm{blc3}}$ denote the travel distances of the three segments under the Base Loop configuration. Trip segment (i), from departure to the first pickup point, depends on the dynamically assigned segment of the Base Loop and thus follows the same distribution of angular segment $\theta(t)$ as in the non-coordination case. Trip segment (ii), to the last drop-off location, remains unchanged. Trip segment (iii), the return to the loop, involves traveling from a random point within the circular city to the nearest point on the Base Loop. Because the Base Loop is located at radius $R/2$, and destinations are uniformly distributed across the circular area, the return distance $D_{\mathrm{blc3}}$ follows a uniform distribution on $[0, R/2]$, $U(0, R/2)$.

$$D_{\mathrm{blc1}}\big(\theta(t)\big) \sim f_{\mathrm{bpn1}}\big(x \big| \theta(t)\big), \tag{17}$$

$$D_{\mathrm{blc2}} \sim f_{\mathrm{bpn2}}(x), \tag{18}$$

$$D_{\mathrm{blc3}} \sim U\left(0, \frac{R}{2}\right), \tag{19}$$

$$d_{\mathrm{blc1}}\big(\theta(t)\big) = d_{\mathrm{bpn1}}\big(\theta(t)\big), \tag{20}$$

$$d_{\mathrm{blc2}} = d_{\mathrm{bpn2}}, \tag{21}$$

$$d_{\text{blc3}} = \frac{R}{4}, \tag{22}$$

where $d_{\text{blc1}}$, $d_{\text{blc2}}$, and $d_{\text{blc3}}$ represent the expected values of their respective travel distance distributions. Unlike the previous two strategies, the angle $\theta(t)$ that determines the service area for each vehicle changes dynamically depending on the number of idle vehicles $n$ along the loop. Since trip segment (i) depends on this dynamically determined $\theta(t)$, the overall service time distribution $G_{\text{blc}}$ and the average service rate $\mu_{\text{blc}}$ also vary across time $t$.

$$G_{\text{blc}}\big(\theta(t)\big) = \frac{D_{\text{blc1}}\big(\theta(t)\big) + D_{\text{blc2}} + D_{\text{blc3}}}{v}, \tag{23}$$

$$\mu_{\text{blc}}\big(\theta(t)\big) = \frac{v}{d_{\text{blc1}}\big(\theta(t)\big) + d_{\text{blc2}} + d_{\text{blc3}}}. \tag{24}$$

This system can be represented as an M/G/C/(C−N) queuing model, using the same capacity parameter $C - N$ as in BPC for consistency. Since the return distance $d_{\text{blc3}} = R/4$ is shorter than the corresponding value in BPN and BPC, BLC is expected to achieve shorter service times, highlighting the additional benefit of loop-based deployment under coordinated operations. However, since the service time distribution $G_{\text{blc}}$ changes dynamically over time depending on $\theta(t)$, simulation is a more appropriate method for evaluating system performance, capturing both temporal variations and spatial reallocations.

## 3. Queuing Efficiency Results

### *3.1. Queuing Simulation Settings*

We conducted discrete-event simulations to evaluate the queuing performance of each deployment strategy beyond analytically tractable cases. The simulations modeled vehicle dispatching across a circular city as multi-server loss queuing systems with Poisson customer arrivals and spatially defined service times. While BPN and BPC permitted closed-form approximations of service times and blocking probability, BLC involved a time-varying service time distribution dependent on the number of idle vehicles, necessitating simulation.

Key input parameters included the demand expressed as the total arrival rate per hour, the number of base points, and the total number of vehicles. Each parameter combination defined a scenario under which BPN, BPC and BLC were consistently evaluated. Service times were generated analytically as the sum of the three trip segments, with distances sampled via rejection sampling from geometric distributions or from exponential distributions. The simulation included a 2-hour warm-up and a 12-hour observation period, with 10,000 replications per scenario. The circular city radius was set to 2.0 km, with vehicles traveling at a constant speed of 20 km/h, and the expected value of the travel time from pickup to drop-off was set to 10 minutes.

To evaluate the system’s performance under dynamic spatial configurations, we analyzed the simulation results based on three key performance indicators: blocking probability, system length, and service time. Blocking probability is defined as the probability that an incoming request is rejected because the maximum allowable number of in-service vehicles has been reached. System length refers to the number of vehicles simultaneously in service, which travel from the base via the pickup and drop-off locations to base, at a given time. Each indicator is measured across eight typical scenarios, combining two vehicle counts (20 and 100), two demand levels (40 and 400 arrival rates per hour), and two base point counts (4 and 10). Although the base point count has no direct effect on vehicle positioning in BLC, it was included to align conditions with BPC for comparison, and it influenced the maximum number of in-service vehicles, which was constrained similarly to the in-service vehicle capacity in BPC. In BPN, we simulated each base as an individual M/G/s/(s-1) queuing model and extrapolated the results to the entire circular city by scaling the base-level performance. Under uniform demand, the citywide blocking probability equals the per-base blocking probability, whereas the average system length is obtained by multiplying the per-base value by the number of bases.

### *3.2. Efficiency Comparison Results*

The results for each of the above typical scenarios are summarized in **Table 2**. **Figure 5** presents the averages of the blocking probability, with vehicle fleet sizes varying from 20 to 100, under scenarios where the base count is 4 and the arrival rate is 400 per hour. **Figure 6** shows the minimum fleet size required to keep the blocking probability below 10% under varying demand levels, assuming 4 bases and 4-vehicle fleet-size increments. **Figure 7** illustrates the distributional characteristics of service times under scenarios where the vehicle count is fixed at 100, the number of base points is 4, and the arrival rate is either 40 or 400 per hour.

**Table 2.** Results of blocking probability, average system length, and average service times across all scenarios

| Scenario | | | Blocking Probability | | | Avg. System Length | | | Avg. Service Time (h) | | |
|---|---|---|---|---|---|---|---|---|---|---|---|
| Vehicles | Demand | Bases | BPN | BPC | **BLC** | BPN | BPC | **BLC** | BPN | BPC | **BLC** |
| 20 | 40 | 4 | 0.200 | 0.023 | **0.011** | 9.49 | 9.87 | **8.87** | 0.298 | 0.253 | **0.224** |
| | | | (0.203) | (0.024) | | (9.47) | (9.87) | | (0.297) | (0.253) | |
| 20 | 40 | 10 | 0.529 | 0.178 | **0.163** | 5.37 | 7.58 | **7.45** | 0.289 | 0.231 | **0.223** |
| | | | (0.534) | (0.179) | | (5.34) | (7.59) | | (0.286) | (0.231) | |
| 20 | 400 | 4 | 0.870 | 0.843 | **0.831** | 15.43 | 15.82 | **15.80** | 0.298 | 0.253 | **0.234** |
| | | | (0.870) | (0.843) | | (15.43) | (15.82) | | (0.297) | (0.253) | |
| 20 | 400 | 10 | 0.920 | 0.893 | **0.890** | 9.20 | 9.88 | **9.88** | 0.289 | 0.231 | **0.224** |
| | | | (0.920) | (0.893) | | (9.20) | (9.88) | | (0.286) | (0.231) | |
| 100 | 40 | 4 | 0.000 | 0.000 | **0.000** | 11.90 | 10.10 | **8.69** | 0.297 | 0.253 | **0.218** |
| | | | (0.000) | (0.000) | | (11.89) | (10.11) | | (0.297) | (0.253) | |
| 100 | 40 | 10 | 0.000 | 0.000 | **0.000** | 11.51 | 9.25 | **8.69** | 0.286 | 0.231 | **0.218** |
| | | | (0.000) | (0.000) | | (11.45) | (9.24) | | (0.286) | (0.231) | |
| 100 | 400 | 4 | 0.265 | 0.108 | **0.043** | 87.31 | 90.10 | **85.56** | 0.297 | 0.253 | **0.224** |
| | | | (0.265) | (0.108) | | (87.32) | (90.10) | | (0.297) | (0.253) | |
| 100 | 400 | 10 | 0.337 | 0.095 | **0.071** | 75.81 | 83.63 | **82.24** | 0.287 | 0.231 | **0.221** |
| | | | (0.338) | (0.095) | | (75.81) | (83.62) | | (0.286) | (0.231) | |

*Note:* Values in parentheses are theoretical values for the simplified M/M queuing model.

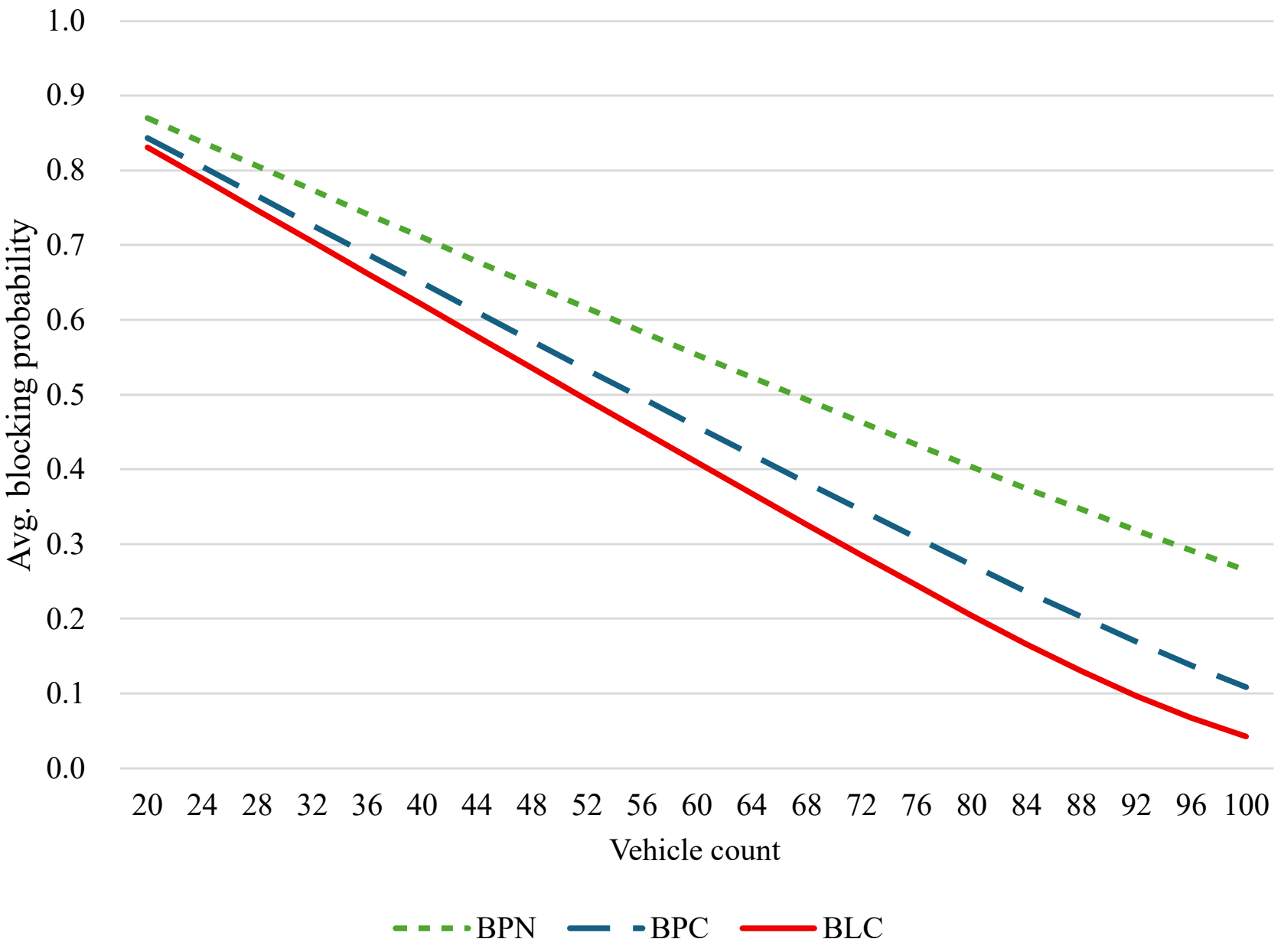

**Figure 5.** Average blocking probability with varying vehicle counts under the scenario of 4 bases and 400/hour demand.

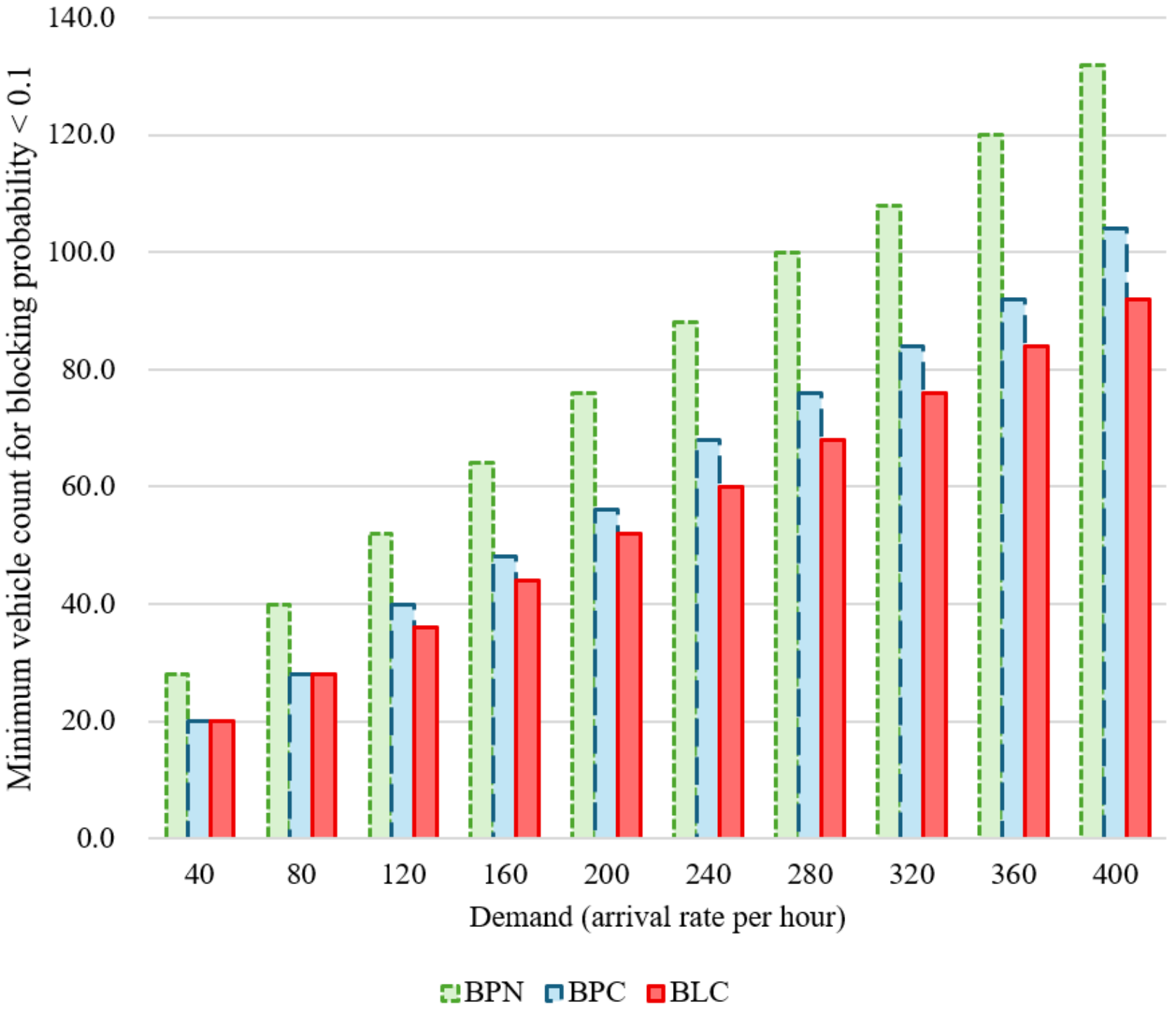

**Figure 6.** Minimum fleet size required to satisfy the blocking-probability threshold under varying demand.

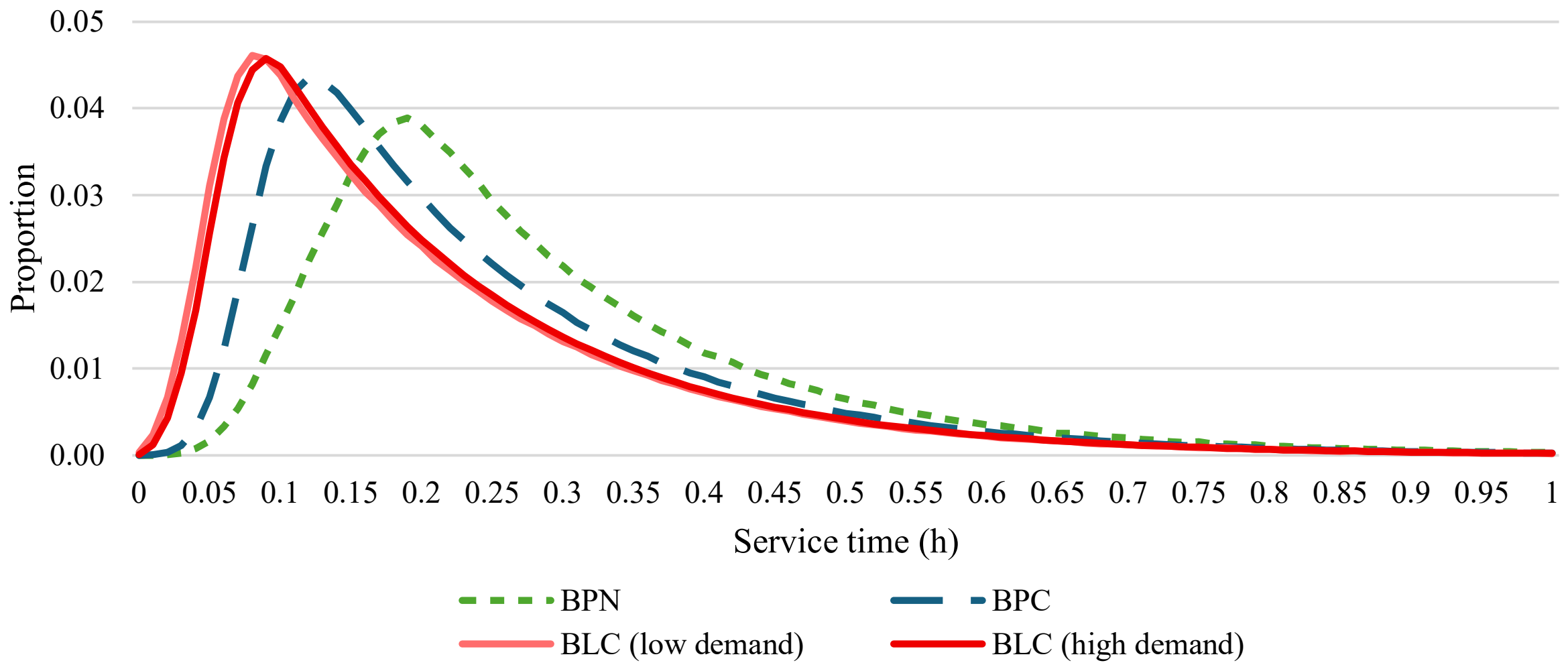

**Figure 7.** Distribution of service times with 40/hour or 400/hour demand under the scenario of 100 vehicles and 4 bases.

The comparison between BPN and BPC demonstrates the benefit of fleet coordination in reducing blocking probability. Comparing BPC with BLC further reveals the additional benefit of loop-based vehicle deployment, with BLC consistently achieving the lowest rejection rates. As shown in **Figure 5**, the increase in the vehicle count drastically lowers blocking probability for all strategies, and BLC shows a steeper improvement due to its spatial flexibility in reallocation.

**Figure 6** further clarifies this implication from a fleet-sizing perspective. The number of vehicles required to satisfy the 10% blocking-probability threshold increases with demand, but BLC requires fewer vehicles than BPN and offers increasing fleet-sizing advantages over BPC as demand grows. At an arrival rate of 400 requests per hour, BLC satisfies the threshold with 92 vehicles, compared with 104 vehicles for BPC and 132 vehicles for BPN. In other words, BLC reduces the required fleet by 12 vehicles relative to BPC and by 40 vehicles relative to BPN under this high-demand condition. These results demonstrate that the Base Loop translates its reliability improvement into a concrete fleet-sizing benefit, requiring substantially fewer vehicles to achieve the same service target.

The same operational advantage is also reflected in the system length, or the number of vehicles in service from departing base to returning to base. **Table 2** shows a generally higher average system length for BPC under these conditions, while BLC exhibits lower values across the same scenarios. BLC maintains a lower average number of in-service vehicles, even with increased demand. This lower system length relative to BPC reflects the shorter service times enabled by its ability to assign vehicles adaptively along the Base Loop in response to spatial variations in request locations.

These performance improvements are fundamentally linked to differences in service times. The results demonstrate that both BPC and BLC achieve shorter service times than BPN, as shown in **Figure 7**. In BPC, vehicles return to the nearest base point rather than their original base, reducing the return distance in trip segment (iii). BLC further shortens service times by enabling vehicles to depart from dynamically distributed positions along the loop in trip segment (i) and return to the nearest point on the loop in trip segment (iii). These mechanisms jointly reduce travel distances and improve overall efficiency.

### *3.3 Theoretical Validity*

Finally, we compared the simulation outcomes with simplified theoretical values derived from the earlier sections. For BPN and BPC, the average service times shown in **Table 2** closely matched the analytically derived expectations, confirming that the simulations accurately reproduced the intended mean service times. The blocking probability and system length values for BPN and BPC also matched well with those predicted by M/M models (Gross et al., 2011). This agreement is attributable to the insensitivity property of the M/G/s/(s-1) and M/G/C/(C-N) models, which are relatively robust to variations in the service time distribution shape, as long as the mean is fixed. This finding has practical implications. In real-world applications where the exact service time distribution is difficult to observe, blocking and congestion can still be estimated accurately using only the average service time.

Furthermore, when the number of base points is sufficiently high, BPC and BLC exhibited similar performance levels. Although the dynamic nature of BLC prevents closed-form analytical evaluation, its performance metrics can be effectively approximated using BPC-based calculations, offering a pragmatic solution for mobility system design.

## 4. Discussion on Fleet Dispatches

This section provides a detailed dispatch simulation to address the key simplifications of the previous queuing models and simulations, in which we assumed an idealized circular city and employed a pure queuing framework. That analysis omitted the actual mechanics of vehicle assignment, especially while returning to base, as well as repositioning time and the temporal overheads of pick up and drop off. Here, we implement a request-driven dispatch simulation on a stylized road network, explicitly modeling each dispatch decision, vehicle routing, reposition event, and pickup/drop-off processes.

As an experimental target for this simulation, we adopted Woven City, a futuristic smart city being developed by Toyota Motor Corp. in Japan’s Shizuoka Prefecture. Woven City features a layered street design comprising vehicle-only streets, streets shared by pedestrians and personal mobility vehicles, and pedestrian-only streets. The city serves as a living laboratory for future mobility, robotics, and AI-driven urban infrastructure, making it particularly suitable for evaluating futuristic fleet deployment strategies through dispatch simulations in a structured and controlled urban setting. We used a stylized network representing a 450-meter by 450-meter area, where two point bases are placed at designated nodes for BPN and BPC, while BLC uses a continuous loop segment (Base Loop) on the vehicular layer for vehicle rebalancing (**Figure 8**).

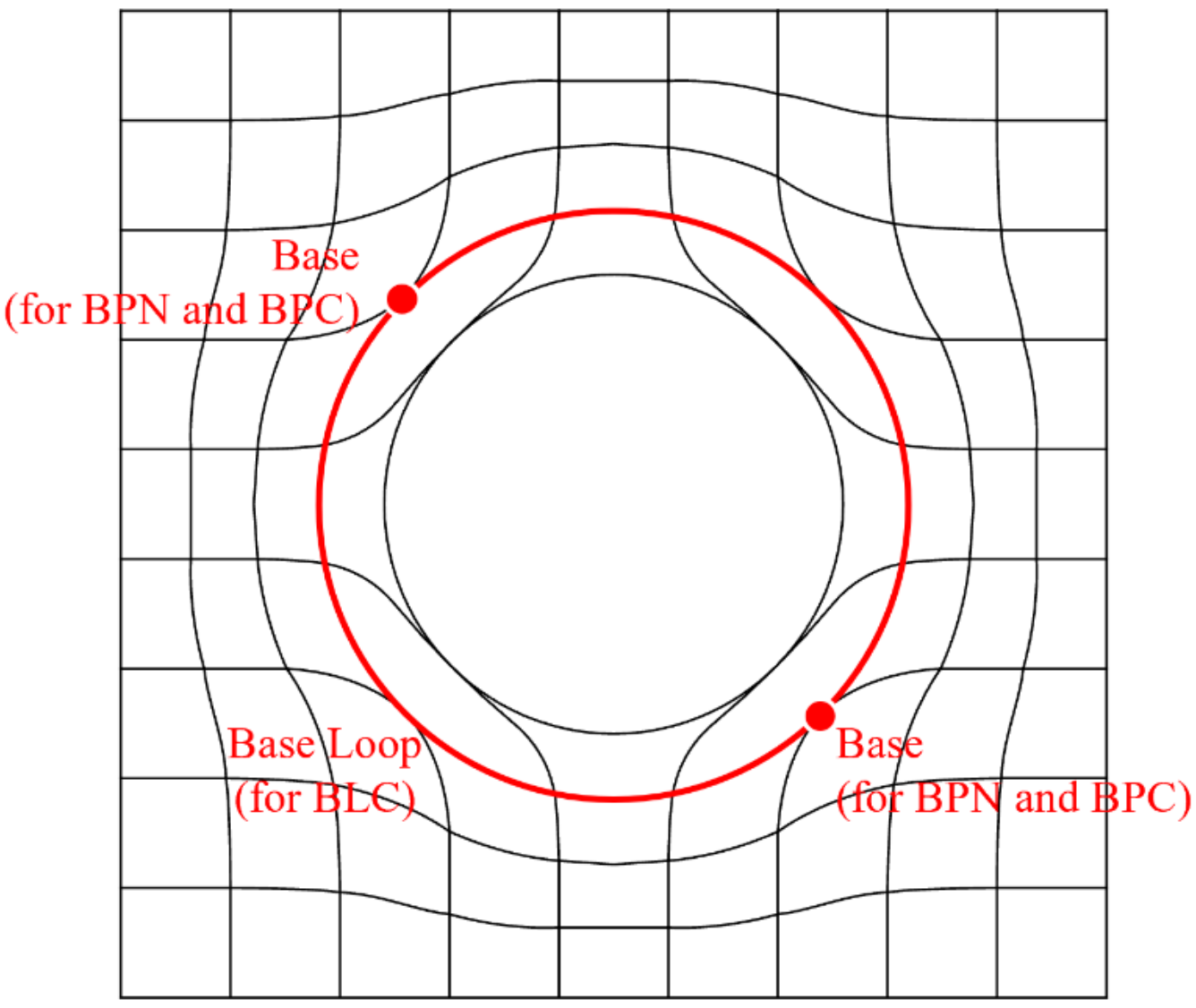

**Figure 8.** Layout of assumed bases on a stylized road network representing Woven City.

### ***4.1. Dispatch Simulation Method***

This simulation models the behavior of an on-demand transportation system in which vehicles are dynamically assigned to service requests and move along a road network. The simulation is time-driven and executed using discrete-event logic, allowing for asynchronous operations across multiple vehicles and requests. Each request, lasting from one pickup to one drop-off location, is evaluated at its simulated arrival time to determine whether a vehicle is available to serve it. Unlike the queuing models in the previous sections, which allowed multiple destinations within a service trip, this dispatch simulation assumes exactly one pickup and one drop-off per request. Vehicle movements are simulated along network links with sub-link position updates, allowing travel times for pickup, drop-off, and base repositioning trips to reflect link lengths and vehicle speed.

**Figure 9** illustrates the processes of request handling and vehicle operations, from request arrival and vehicle assignment to pickup, drop-off, and subsequent repositioning. In BPN, a request is accepted only if at least one vehicle would remain available at the base responsible for the request after assignment; in BPC and BLC, at least N vehicles must remain available across the fleet after assignment, where N denotes the number of base points used in BPN and BPC. If these conditions are not satisfied, the request is blocked, and no further processing occurs for that request. Otherwise, the request is assigned to the nearest eligible vehicle, which then transitions through the following states: traveling to the pickup location, engaging in the pickup operation, traveling to the drop-off location, and engaging in the drop-off operation. After completing the drop-off operation, the vehicle begins returning to a base, with its return destination and subsequent repositioning determined by the rules of each strategy. In BPN, the vehicle deterministically returns to the base point where it was originally positioned. In BPC, the vehicle returns to a base point, and other vehicles are simultaneously repositioned in such a way that the number of vehicles at each base becomes as balanced as possible while minimizing the total travel distance. In BLC, the vehicle returns to the nearest node on the designated Base Loop and, simultaneously, all idle vehicles, including the returning one, are repositioned so that they are evenly spaced along the loop. In BPN and BPC, vehicles waiting at base points remain stationary, whereas in BLC vehicles on the Base Loop may either remain stationary or continue repositioning along the loop. Notably, in BPC and BLC, even while a vehicle is en route to the base or undergoing rebalancing, it may be reassigned to a new request. In BPN, vehicles returning to their respective bases can only be reassigned to requests whose pickup locations fall within the designated area served by that base.

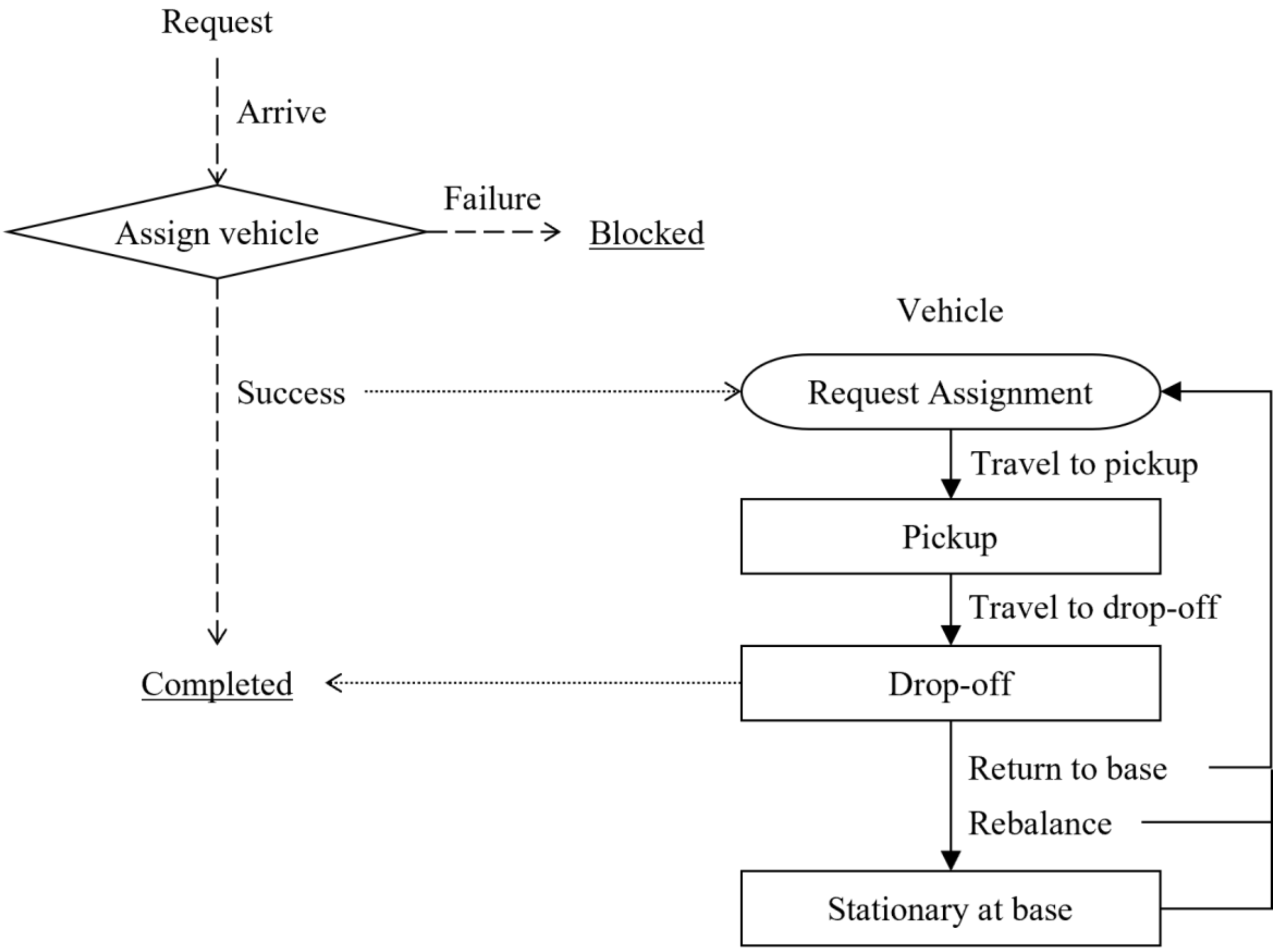

**Figure 9.** Process flow of a request assigned to a vehicle in the dispatch simulation.

Each simulation run began with a warm-up period of two hours, to eliminate initial transient effects, followed by a 12-hour window during which evaluation indicators were collected. The indicators were the probability of blocking; the service time, defined as the duration from request assignment until the vehicle either returns to its base or is reassigned to another request; the system length, defined as the number of vehicles within this service period at a given time; and the status time breakdown, which recorded the proportion of time each vehicle spent in different operational states, such as traveling to the pickup location, picking up, traveling to the drop-off location, dropping off, returning to the base, repositioning, and stationary at the base. The total fleet size was fixed at 10 vehicles. Vehicles traveled at a constant speed of 10 km/h. The time required for pickup and drop-off operations was set to one minute each.

## *4.2. Performance under Uniform Demand*

In this experiment, service requests were generated according to a Poisson process with arrival rates set at 20, 40, 60, 80, or 100 requests per hour, depending on the scenario. For each scenario, a set of 100 request sequences was generated to ensure statistical robustness. Each request was assigned a pickup and drop-off node pair uniformly at random from the nodes in the network.

**Figure 10** shows the average blocking probability across different arrival rates, with 95% confidence intervals indicated by error bars. BPN exhibited the highest blocking probability, reflecting frequent request rejections. The coordinated strategies demonstrated improved performance: Although the differences between BLC and BPC were occasionally small, BLC consistently yielded a lower blocking probability than BPC across all demand levels, confirming its superior service completion rate.

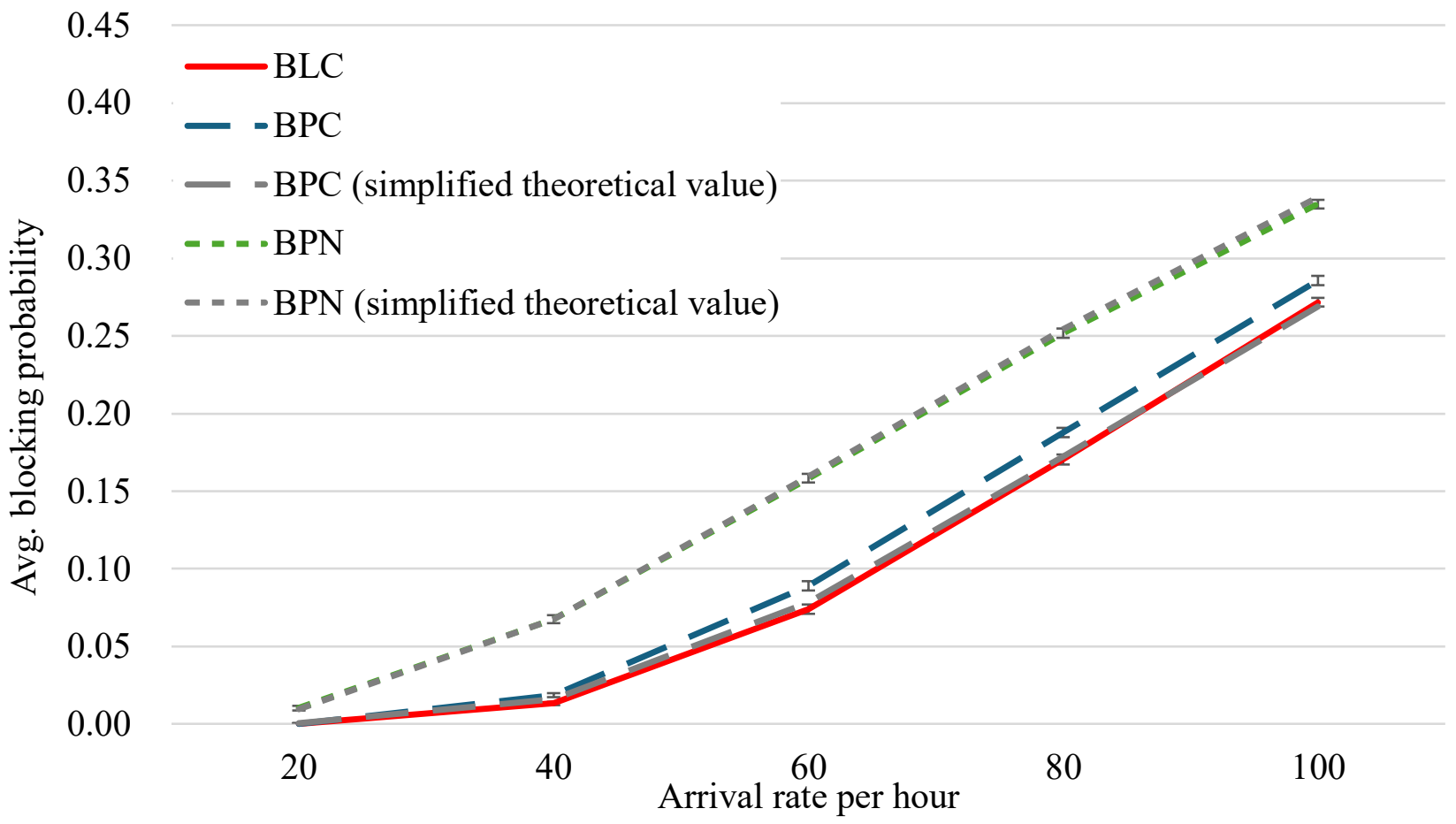

**Figure 10.** Average blocking probability with varying arrival rates.

The dispatch simulations incorporate realistic vehicle behaviors such as en route reassignment, which makes it difficult to derive the expected service time theoretically. Therefore, for theoretical comparison, we adopted a simplified assumption based on the circular city model, where the service time includes travel from base departure through pickup to drop-off, but excludes the return trip. Furthermore, we adopted the M/M queuing assumption to calculate the blocking probability and system length. Despite the strong simplifications, these theoretical values aligned reasonably well with the simulation results for blocking probability. This suggested that even simplified models can offer practical insights into performance estimation.

**Figure 11** illustrates the breakdown of time allocation per vehicle across operational states. The states “to pickup,” “to drop-off,” “to base,” and “rebalancing” represent vehicle movement, and the total vehicle travel distance corresponds to the sum of these travel times multiplied by the vehicle speed. In BPN, a large portion of time was spent stationary or returning to base, reflecting the lack of coordination and inefficient routing to fixed base points. BPC and BLC reduced time in both of these categories. Moreover, both BLC and BPC allocated more time to productive service activities, from traveling to pickup through completing drop-off. In particular, BLC showed the lowest stationary time and the highest rebalancing time, highlighting its active coordination mechanism, while also implying a larger share of movement-related states and consequently longer vehicle travel distances. Although this coordination increases vehicle travel activity, it enables vehicles to maintain spatial balance and respond more quickly to requests, thereby improving overall service efficiency. As a result, BLC was especially efficient in base-to-service travel, with shorter durations for travel to pickup and drop-off locations compared to BPC. This efficiency contributed to its lower blocking probability and enhanced overall performance.

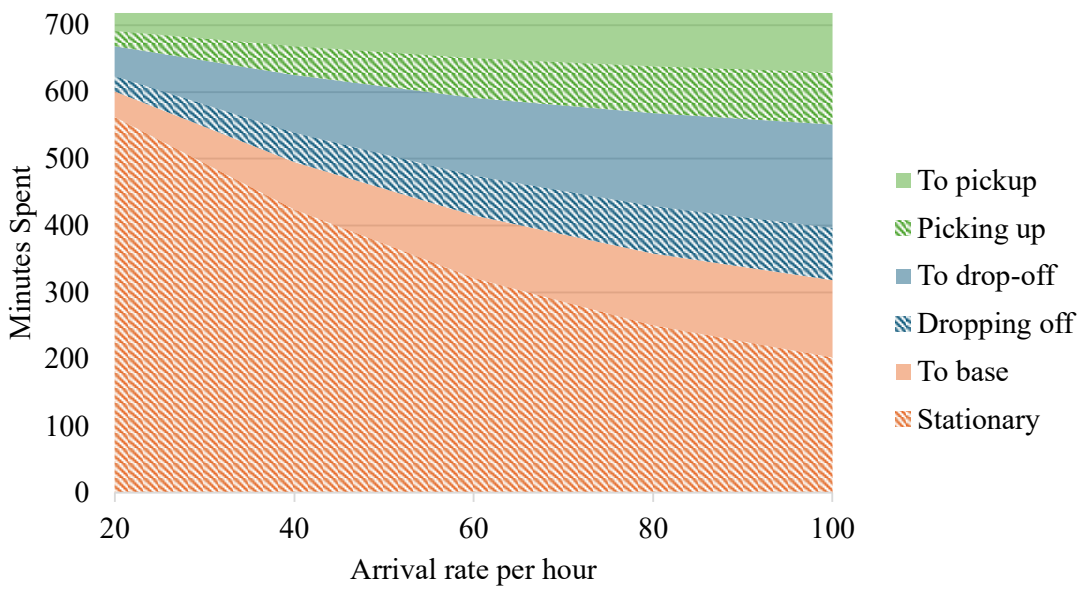

**(a)** BPN

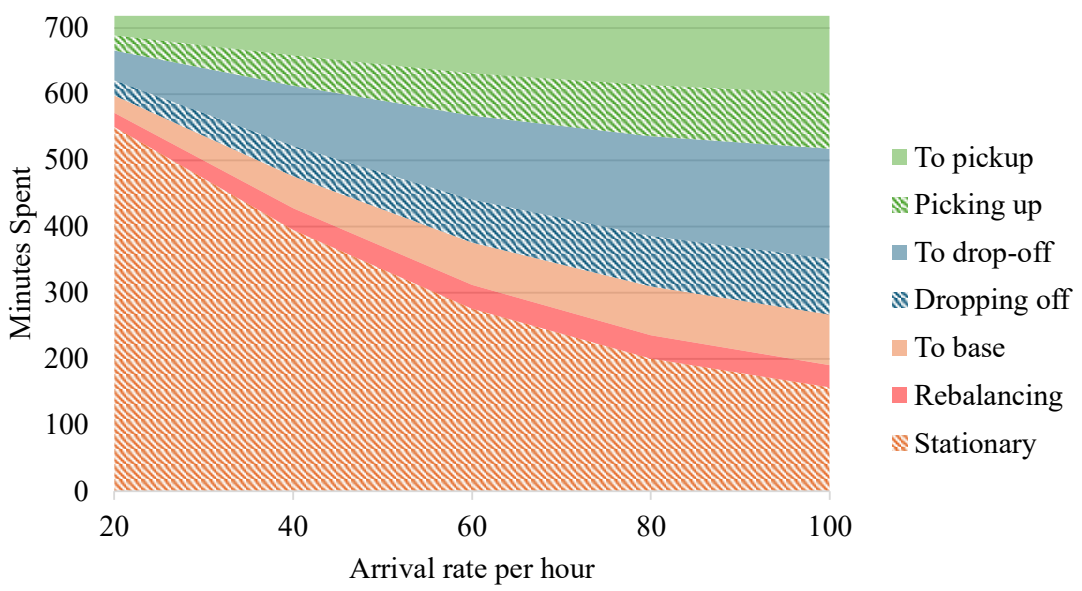

**(b)** BPC

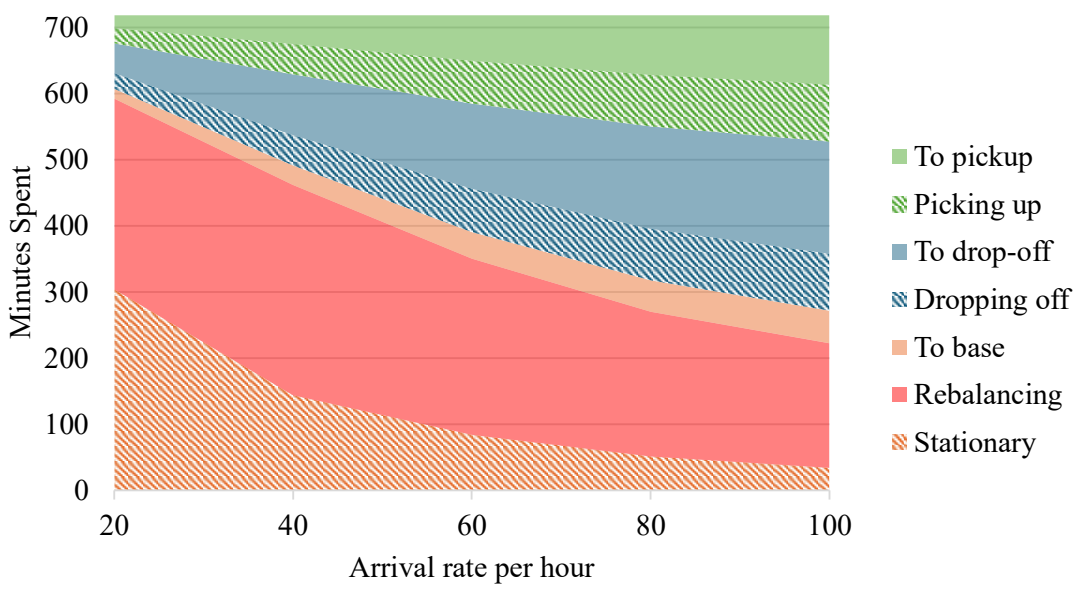

**(c)** BLC

**Figure 11.** Breakdown of time allocation across operational states.

### ***4.3. Performance under Spatially Concentrated Demand***

To examine how fleet deployment strategies perform when demand is spatially uneven, we conducted dispatch simulations in which service requests were probabilistically concentrated within one quarter of the network. Unlike the setting in Section 4.2, where request pickup and drop-off were uniformly distributed across the network, requests in this experiment were generated according to a Poisson process whose pickup and drop-off nodes were sampled so that a specified proportion of requests occurred within the designated quarter region with the arrival rate set at 60 requests per hour. The degree of spatial imbalance is controlled by the quarter demand concentration parameter, which represents the probability that a request originates from this quarter, while the remaining requests are distributed across the rest of the network.

Five fleet deployment strategies were evaluated in this experiment: BPN, BPC, and BLC, together with two adaptive strategies, Base Points with Coordination Adapted to Concentrated Demand (BPC-CD) and Base Loop with Coordination Adapted to Concentrated Demand (BLC-CD). These strategies adapt vehicle allocation to spatial demand concentration by repositioning more idle vehicles in the quarter region where requests are more likely to occur. Examples of such vehicle distributions at base points and along the Base Loop are illustrated in **Figure 12**. In BPC-CD, the coordinated repositioning process allocates more vehicles to a base point located in the concentrated quarter. In BLC-CD, the spacing of idle vehicles along the Base Loop is adjusted so that vehicles are distributed more densely along loop segments corresponding to the concentrated quarter and more sparsely elsewhere. These allocations are determined by weighting the target positions of vehicles according to the demand concentration parameter so that segments associated with the quarter region receive a larger proportion of vehicles. As in the original coordinated strategies, idle vehicles are repositioned toward these target positions while favoring assignments that keep the total repositioning distance small.

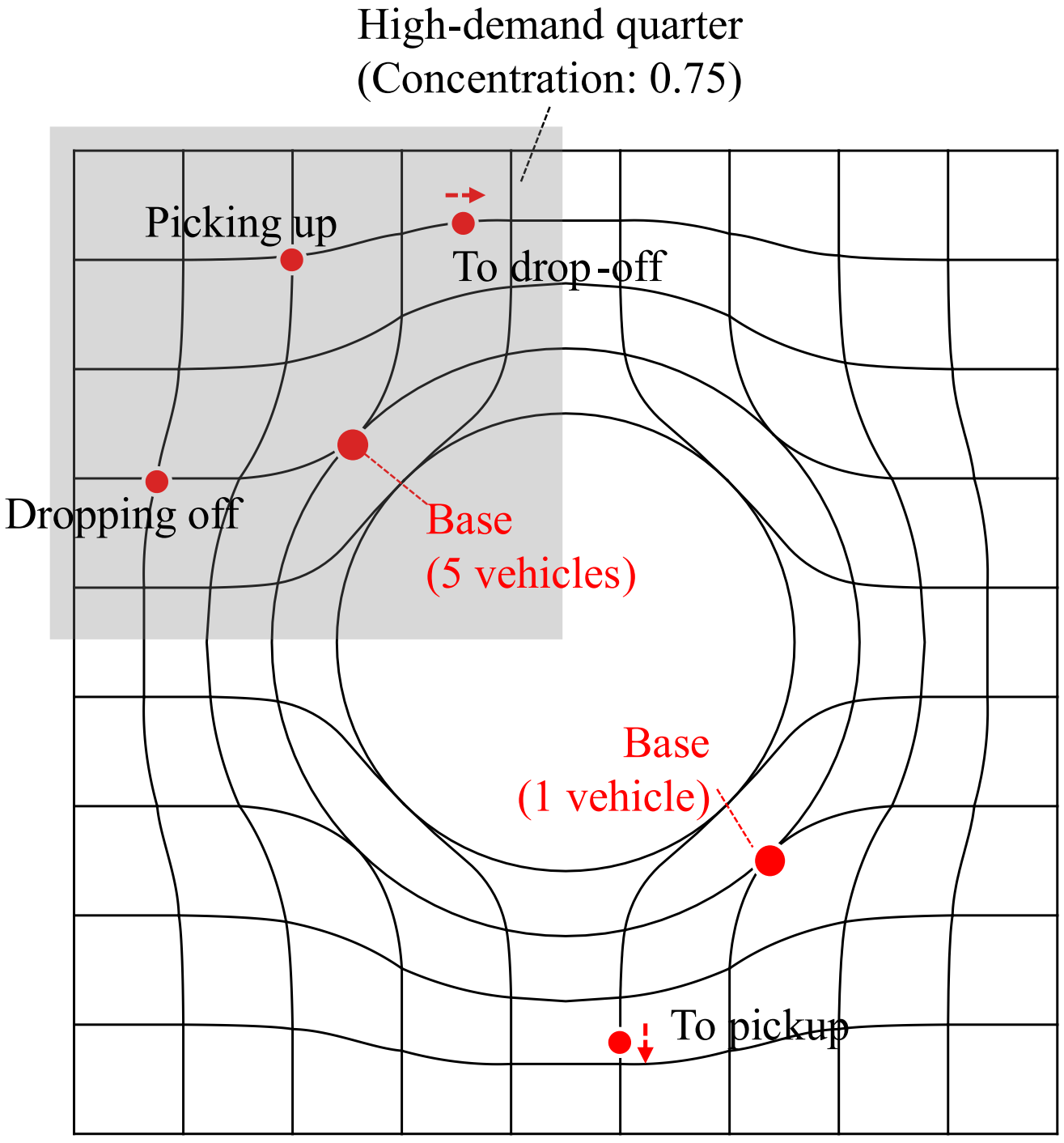

**(a)** BPC-CD

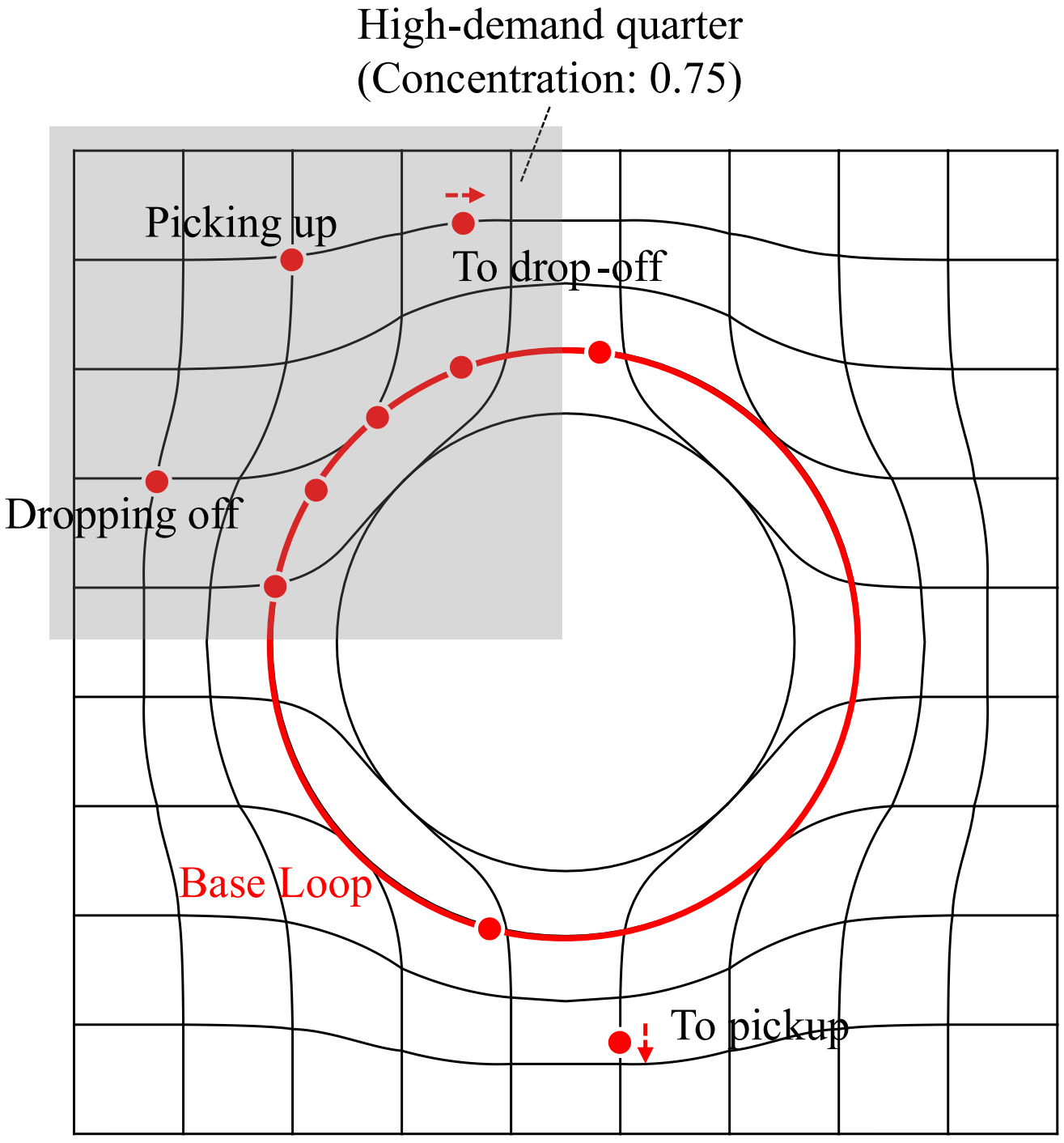

**(b)** BLC-CD

**Figure 12.** Example demand-adaptive vehicle distributions for the BPC-CD (Base Points with Coordination Adapted to Concentrated Demand) and BLC-CD (Base Loop with Coordination Adapted to Concentrated Demand) strategies.

**Figure 13** illustrates how the blocking probability varies as demand becomes increasingly concentrated in the quarter region. The uncoordinated BPN strategy performs poorly under concentrated demand, as vehicles assigned to other parts of the network cannot respond effectively to requests in the concentrated area. The coordinated strategies perform substantially better, as fleet-wide vehicle allocation and repositioning enable vehicles to respond to spatially uneven demand without being tied to their original bases. However, the demand-adaptive variants (BPC-CD and BLC-CD) do not consistently outperform their original counterparts. When demand is not fully concentrated, allocating more vehicles to the high-demand quarter may reduce service coverage elsewhere, potentially even worsening overall performance. In contrast, when demand is entirely concentrated within the quarter, demand-adaptive vehicle allocation yields slightly lower blocking probabilities. Overall, the small differences between the original strategies and their CD variants suggest that fleet coordination alone provides robust performance even under spatially concentrated demand.

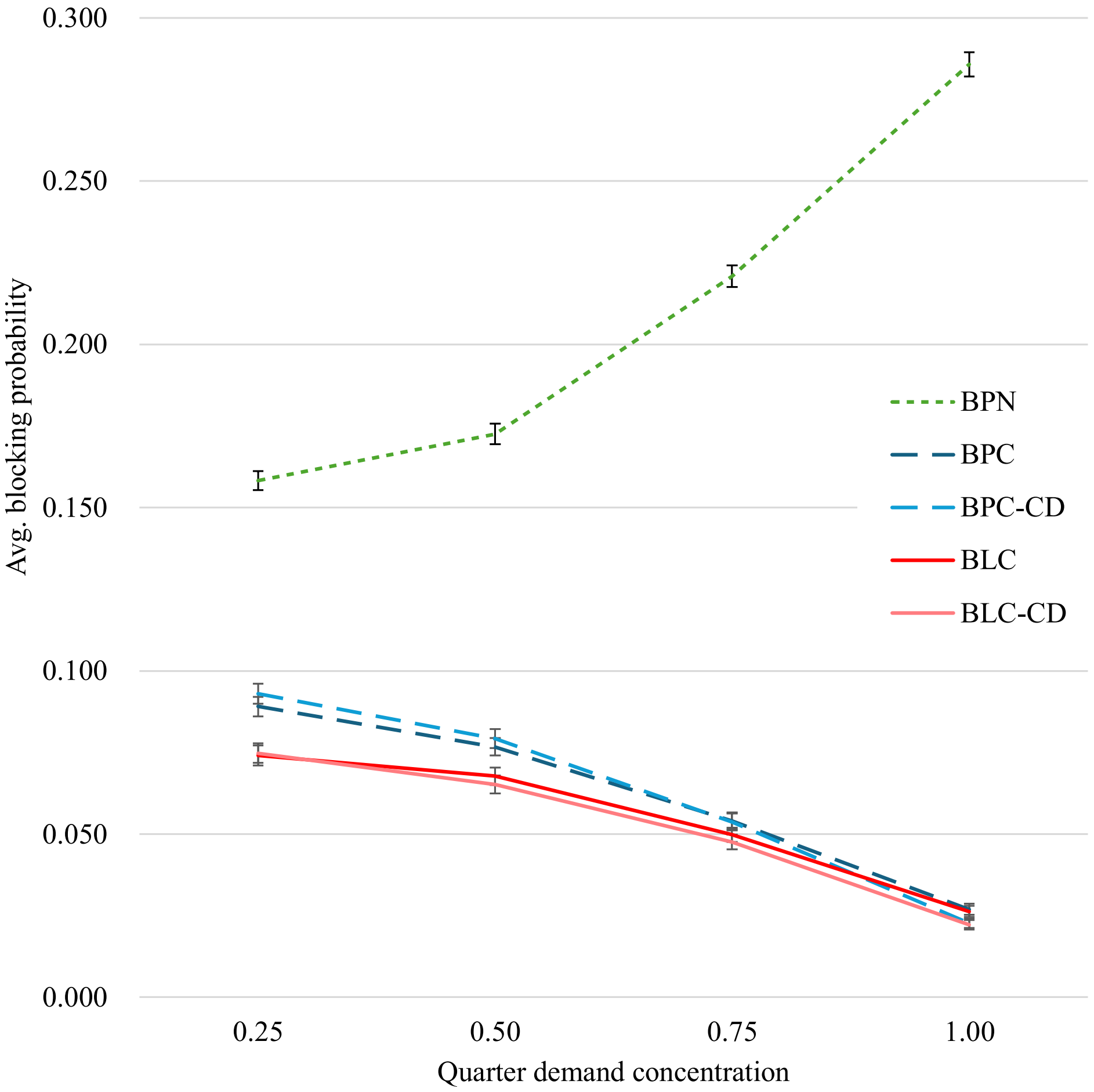

**Figure 13.** Blocking probability under varying demand concentration.

## 5. Implementation Pathways for the Base Loop

The Base Loop concept links fleet deployment with infrastructure design by using a loop-shaped road corridor as the foundation for coordinated vehicle operations. By restricting the waiting and circulation space of idle vehicles to a loop-shaped road corridor, the Base Loop reduces the coordination problem to a linear spatial structure, thereby clarifying the communication range and control domain required for vehicle coordination. Within such a structured and spatially bounded environment, vehicle coordination can be facilitated by the targeted deployment of V2I/V2X technologies supported by roadside units and edge computing systems (Liu et al., 2021; Zhang et al., 2025). However, deploying such technologies raises several challenges, including installation costs, standardization, cybersecurity, and communication reliability in mixed traffic environments. The concentration of these systems along specific corridors, rather than across the entire urban road network, may reduce the infrastructure requirements for coordinated fleet operations.

Because vehicles using the Base Loop perform intermittent repositioning and circulation, it is necessary to consider energy supply systems capable of supporting long-duration operation. Multiple studies have addressed the spatial distribution of electric vehicle charging stations and fleet operations under energy constraints, indicating that energy supply remains a major operational challenge (Loeb and Kockelman, 2019; Yang et al., 2023). Energy consumption was estimated from the simulation results in Section 4.2 for an arrival rate of 60 requests per hour by multiplying the time spent in the movement states of “to pickup,” “to drop-off,” “to base,” and “rebalancing” by vehicle speed and the energy use rate per unit distance. Charging potential was estimated using the parameter settings reported by Honma et al. (2024), assuming that DWPT is installed along the loop corridor and that vehicles can receive power continuously while circulating or waiting on the loop. **Figure 14** compares the cumulative energy consumption of each vehicle with the corresponding charging potential supplied by DWPT during the analysis period. The results show that the charging potential consistently and substantially exceeds the energy consumption across all vehicles and simulation runs. This positive energy margin suggests that DWPT could meet the energy requirements of Base Loop operations under the assumed conditions. This highlights the potential for jointly configuring fleet deployment and charging infrastructure along a loop corridor to support long-duration autonomous mobility services.

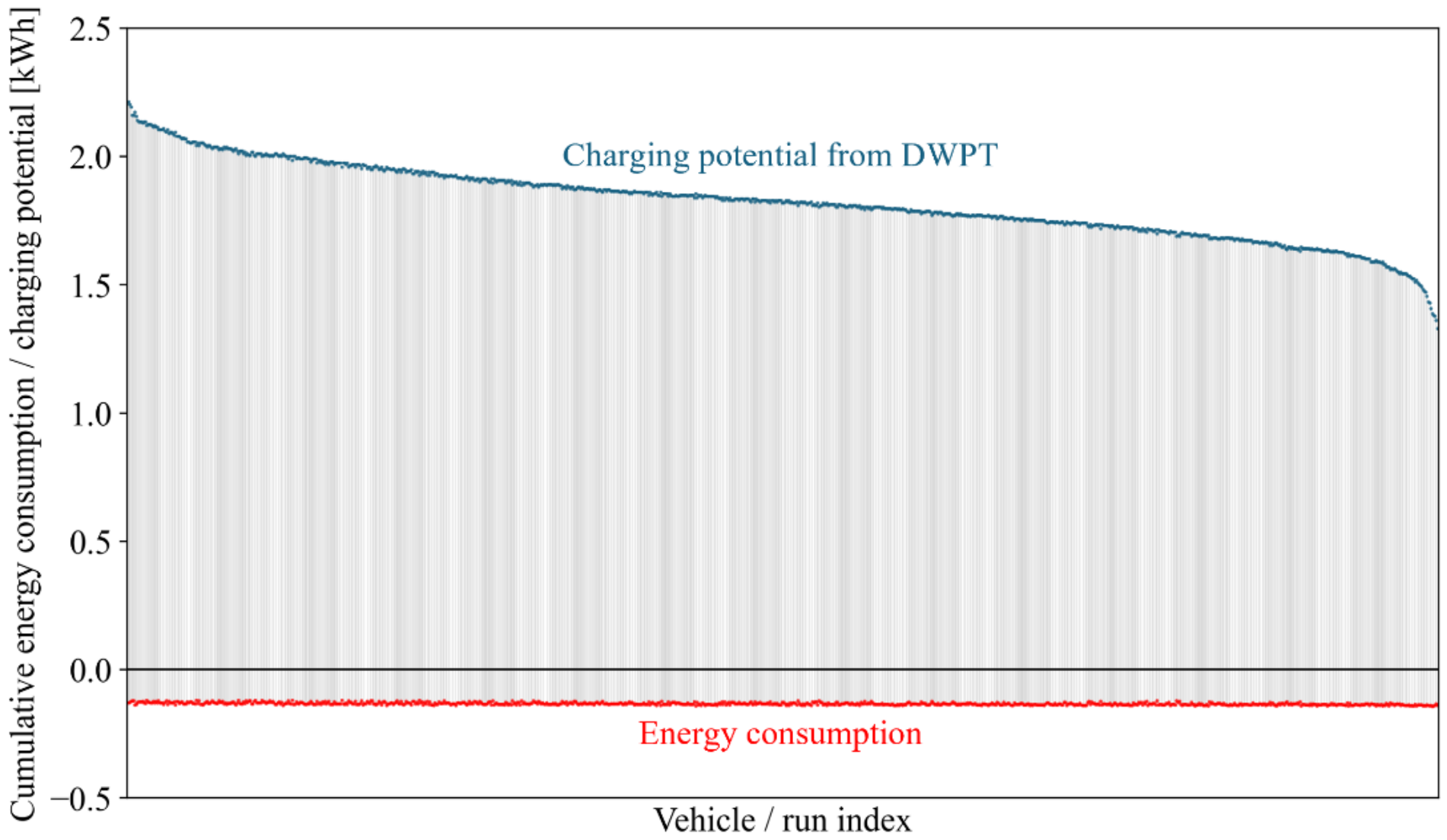

**Figure 14.** Cumulative energy consumption and charging potential from DWPT (Dynamic Wireless Power Transfer).

The implementation of the Base Loop requires institutional arrangements for road-use rules and responsibilities for system provision and management. These include defining the respective roles of road authorities, communication providers, and mobility service operators and addressing the allocation of limited urban road space. A realistic implementation pathway could begin with experimental deployment in spatially bounded environments such as planned smart city districts or university campuses. Following validation in such controlled environments, the Base Loop may be considered for gradual extension to dedicated CAV corridors and eventual integration into mixed-traffic urban mobility networks, while accounting for speed variability and physical road constraints such as narrow streets and steep slopes.

## 6. Conclusion

We explored a new approach to fleet deployment in on-demand transportation using autonomous vehicles, proposing the Base Loop for a coordinated, line-based configuration. Analytical models and simulations—both abstract and network-based—demonstrated that, while the uncoordinated point base strategy can result in high rejection rates and inefficiency, the coordinated strategies improve performance through rebalancing. The Base Loop with coordination achieved higher service efficiency than the base point strategies by maintaining spatial balance, lowering the blocking probability, and shortening service time, particularly under high-demand scenarios. Coordinated deployment also provided robust performance under spatially uneven demand conditions. Loop-based deployment also required fewer vehicles to achieve a given service-level target in the queuing analysis. Furthermore, simplified queuing models using mean service times provided useful approximations of fleet performance, offering practical advantages for system evaluation and design.

Beyond operational efficiency, the Base Loop concept highlights the importance of integrating spatial design with fleet coordination mechanisms in on-demand transportation systems. Rather than relying solely on fixed parking depots, streets themselves can function as an operational platform for coordinating vehicle availability across space. The energy analysis further suggests that in-motion charging infrastructure along the loop could meet operational energy requirements under the assumed conditions. This perspective points toward a new paradigm for urban mobility design in which streets serve as dynamic, decentralized, and energy-integrated service corridors, with implications for the allocation of urban road and parking space.

## CRediT authorship contribution statement

Hiroyuki Hasada: Conceptualization, Data curation, Methodology, Software, Visualization, Writing – original draft, Writing – review & editing. Motoya Ueda: Conceptualization, Methodology. Yudai Honma: Conceptualization, Methodology, Supervision. All authors read and approved the final manuscript.

## Funding

This work was supported by JSPS KAKENHI Grant Number JP24K01109. The funder had no role in the study design, data collection, analysis or interpretation, preparation of the manuscript, or decision to submit the article for publication.

## Declaration of generative AI and AI-assisted technologies in the manuscript preparation process

During the preparation of this work, the authors used Claude (Anthropic) and ChatGPT (OpenAI) for coding assistance and manuscript drafting. After using these tools, the authors reviewed and edited the content as needed and take full responsibility for the content of the published article.